\documentclass[12pt]{article}
\usepackage{graphicx} 
\usepackage[a4paper,margin=1in]{geometry}
\usepackage{amsmath,amssymb,amsthm,mathtools}
\usepackage{enumitem}
\usepackage{microtype}
\usepackage[numbers,sort&compress]{natbib}
\usepackage{tikz}
\usetikzlibrary{calc,positioning}

\usepackage[
  colorlinks=true,
  linkcolor=blue,
  citecolor=blue,
  urlcolor=blue,
  pagebackref=true
]{hyperref}
\usepackage[nameinlink,noabbrev]{cleveref}
\renewcommand*{\backref}[1]{}

\renewcommand*{\backrefalt}[4]{%
  \ifcase #1\relax
  \or
    \space #2%
  \else
    \space #2%
  \fi
}
\DeclareMathOperator{\diag}{diag}
\DeclareMathOperator{\supp}{supp}

\newcommand{\affl}[3]{%
	\noindent #1,
	\textsc{#3}\\
	Email: \texttt{#2}\\[1.5pt]
}

\allowdisplaybreaks
\numberwithin{equation}{section}

\newtheorem{theorem}{Theorem}[section]
\newtheorem{lemma}[theorem]{Lemma}

\newtheorem{corollary}[theorem]{Corollary}
\theoremstyle{definition}
\newtheorem{definition}[theorem]{Definition}
\newtheorem{notation}[theorem]{Notation}
\theoremstyle{remark}
\newtheorem*{remark}{Remark}
\theoremstyle{plain}
\newtheorem{claim}{Claim}

\crefname{claim}{claim}{claims}
\Crefname{claim}{Claim}{Claims}

\title{Local Refinements of Spectral Bounds for $K_{2,t}$-Free and Induced $K_{1,t}$-Free Graphs}
\author{Rajat Adak, Abhay Jayarajan, M. Rajesh Kannan, Rahul Roy}
\date{}

\begin{document}

\maketitle

\begin{abstract}
We establish upper bounds for the adjacency and Laplacian spectral radii of a graph in terms of local structural parameters, yielding refinements of bounds for graphs with forbidden subgraphs. Let $G$ be a finite simple graph with at least one edge, order $n$, maximum degree $\Delta(G)$, adjacency spectral radius $\rho(G)$, and Laplacian spectral radius $\mu(G)$. For a vertex $v \in V(G)$, let $N_G(v)$ denote the open neighborhood of $v$. Define the maximum total $s$-codegree by $\kappa_s(G) =\max\limits_{v\in V(G)}\sum\limits_{\substack{S\ni v \\ |S|=s}}\big|\bigcap\limits_{u\in S}N_G(u)\big|$. For $\kappa_2(G)=\max\limits_{v\in V(G)}
\sum\limits_{u\in V(G)\setminus\{v\}}|N_G(u)\cap N_G(v)|,$ we prove that $$\rho^2(G) -\rho(G)\leq\kappa_2(G).$$ 
For $K_{2,t}$-free graphs, the estimate $\kappa_2(G)\leq(t-1)(n-1)$ recovers Nikiforov’s bound. More generally, for $s \geq 2$, we prove that $$\rho(G)(\rho(G)-1)\cdots(\rho(G)-s+1)\leq(s-1)!\,\kappa_s(G)$$ whenever $\rho(G)\geq s-1$; for $K_{s,t}$-free graphs with $2\leq s\leq t$, this gives $\rho(G)\leq(t-1)^{1/s}(n-1)^{1-1/s}+s-1$.

Next, let $a(v)$ be the independence number of the neighborhood graph $G[N_G(v)]$, and set
$\sigma(G)=\max\limits_{uv\in E(G)}\sqrt{a(u)a(v)}.$
We prove that
$$
\mu(G)\leq\frac{2\sigma(G)}{\sigma(G)+1}(\Delta(G)+1),
$$
which recovers the bound of Liu and Ning for induced-$K_{1,t}$-free graphs, since
then $\sigma(G)\le t-1$. Equality in the bound on $\mu(G)$ holds if and only if $G$ is a disjoint union of
cliques or has a component obtained from a connected $\sigma(G)$-regular bipartite
graph by replacing each vertex with a clique of order $(\Delta(G)+1)/(\sigma(G)+1)$
and completely joining the cliques of adjacent vertices. In particular, this
determines all extremal graphs for the Liu--Ning bound. The bounds on $\kappa_2(G)$ and $\sigma(G)$ hold without any forbidden-subgraph assumption, and they strictly improve the earlier bounds whenever the local
parameter is smaller than its forbidden-subgraph bound.
\end{abstract}



\section{Introduction}
Spectral extremal graph theory investigates how restrictions on the structure of a graph control the eigenvalues of its associated matrices. A central problem is to bound the adjacency or Laplacian spectral radius under a forbidden-subgraph assumption. However, because forbidden subgraphs typically impose uniform conditions on local substructures, the resulting global bounds often lose detailed graph information. To capture these finer details, recent research develops local refinements that keep track of individual vertices or edges.

Throughout the paper, all graphs contain at least one edge, finite and simple. Let $G$ be a graph of order $n$, with adjacency matrix $A(G)$ and Laplacian matrix $L(G)=D(G)-A(G)$, where $D(G)$ is the diagonal degree matrix. We denote their largest eigenvalues by $\rho(G)$ and $\mu(G)$, respectively, and write $\Delta(G)$ for the maximum degree. For a vertex $v$, let $N_G(v)$ (resp. $N_G[v])$ be its open (resp. closed) neighborhood. For a subset $U$ of $V(G)$, let $G[U]$ denote the graph induced by vertices in $U$. The independence number of a graph $G$, denoted by $\alpha(G)$, is the maximum number of vertices in $G$ such that no two of them are adjacent. We distinguish throughout between forbidding a subgraph and excluding an induced subgraph.

\subsection{Local Refinements}
    The use of local parameters has led to refinements of several classical extremal inequalities. Brada\v{c}~\cite{bradac} and Malec and Tompkins~\cite{DBLP:journals/ejc/MalecT23} developed localized versions of classical extremal results, including Tur\'an's theorem and the Erd\H{o}s--Gallai theorem, using parameters assigned to edges. Adak and Chandran~\cite{adak2025vertex,adak2027vertex,adak2025turan} obtained corresponding local refinements using parameters assigned to vertices. In the spectral setting, Liu and Ning~\cite{liu2025new,liu2026local} established local and weighted refinements of spectral Tur\'{a}n inequalities by leveraging the sizes of cliques containing specific vertices or edges. Similarly, Kannan et al.~\cite{kannan2025localization,kannan2026localized} provided several localized extensions of classical spectral Tur\'{a}n-type bounds for both the adjacency and signless Laplacian spectral radii. Recently, localized problems were also studied in the signed graph setting~\cite{xie2026localization}.
    \subsection{Bounds on Eigenvalues with a forbidden structure}
    Our first result concerns the adjacency spectral radius. Nikiforov~\cite{nikiforov2007bounds} proved that every $K_{2,t}$-free graph of order $n$, where $t\geq2$, satisfies
\begin{equation}\label{nikiforov1}
    \rho(G)\leq
\frac{1+\sqrt{1+4(t-1)(n-1)}}{2}.
\end{equation}
Equivalently,
\begin{equation}\label{nikiforov2}
    \rho(G)^2 - \rho(G)\leq
(t-1)(n-1).
\end{equation}

In fact, \eqref{nikiforov1} is the case $k=l=t-1$ of a more general bound of Nikiforov~\cite{nikiforov2007bounds} for graphs containing neither the book $B_{k+1}$, consitisting of $k+1$ triangles sharing a common edge, nor $K_{2,l+1}$.

The exclusion of $K_{2,t}$ is equivalent to requiring that every pair of distinct vertices have at most $(t-1)$ common neighbors. In this paper, we obtain a local refinement of Nikiforov’s bound by retaining the variation in these common-neighborhood sizes.

A related question arises for the Laplacian spectral radius when the forbidden configuration is an induced star. A graph is induced-$K_{1,t}$-free precisely when every vertex neighborhood has independence number at most $(t-1)$.  Laplacian bounds under this restriction were studied by Aharoni, Alon, and Berger~\cite{https://doi.org/10.1002/jgt.22004}. For fixed $t\geq2$, they obtained the asymptotic bound
$$\mu(G)\leq
\left(2-\frac{1}{2t-2}+o(1)\right)\Delta(G)$$
as $\Delta(G)\to\infty$, and asked whether the leading coefficient could be reduced to $(2-2/t)$. Liu and Ning~\cite{liu2026largest} recently answered this question by proving the sharp bound
\begin{equation}\label{liuning}
    \mu(G)\leq\frac{2(t-1)}{t}\bigl(\Delta(G)+1\bigr).
\end{equation}

The use of local information in spectral estimates has a substantial history. For example, the classical maximum-degree bound is
$$\rho(G)\leq\Delta(G).$$

Favaron et al.~\cite{favaron1993some} and Cao~\cite{cao1998bounds} obtained the local estimate
$$\rho(G)\leq
\max_{v\in V(G)}
\sqrt{\sum_{u\in N_G(v)}d(u)},$$
where $d(u)$ is the degree of the vertex $u$. Since
$$\sum_{u\in N_G(v)}d(u)
\leq d(v)\Delta(G)
\leq\Delta(G)^2,$$
it recovers the maximum-degree bound while allowing a sharper estimate by retaining the degrees within individual neighborhoods. This provides an early precedent for refining global spectral bounds through local structural information.

Our results follow the same principle, refining the corresponding spectral bounds by retaining local information on codegrees and neighborhood independence numbers.

\section{Our Results}
\subsection{Bound on Adjacency Spectral Radius}
\begin{notation}
    For each $u,v \in V(G)$, define their codegree by $$c(u,v) = |N_G(u)\cap N_G(v)|.$$ 
    More generally, for a subset $S$ of $V(G)$ define $$c(S) = \left|\bigcap_{u \in S}N_G(u)\right|$$
    For a vertex $v \in V(G)$ and $s \in [n]$ define
    $$k_s(v)= \sum \limits_{\substack{S \subseteq V(G) \\ \vert S \vert =s \\  v \in S}}c(S)$$
    and
    $$\kappa_s(G)= \max \limits_{v \in V(G)} k_s(v).$$
    In particular, $k_2(w) = \sum \limits_{u \neq w}c(u,w)$ for each $w \in V(G)$, and it is easy to see that $$k_2(w)= \sum \limits_{u \in N_G(w)}d(u) -d(w).$$ We call $\kappa_2(G)$ the maximum total codegree, and $\kappa_s(G)$ the maximum total $s$-codegree.
\end{notation}

\begin{definition}\textup{\cite[Section 2]{MR2250348}}
    A graph $G$ is called $2$-walk $(a,b)$ linear if there exist unique rational numbers $a,b$ such that $A(G)^2 \mathbf{1}=aA(G)\mathbf{1}+b \mathbf{1}$, where $\mathbf{1} \in \mathbb{R}^n$ is the all-ones vector and $n = |V(G)|$. A graph is called $2$-walk linear if it is $2$-walk $(a,b)$ linear for some rational constants $a,b$.
\end{definition}

\begin{definition}
    An eigenvalue of a graph $G$ is said to be main if it has an associated eigenvector whose entries add to a non-zero constant.
\end{definition}
\begin{lemma} \textup{\cite[Theorem 2.4, Corollary 2.5]{MR1944680}}\label{lem:main_evalues}
    A graph $G$ has exactly two main eigenvalues if and only if $G$ is $2$-walk linear. Moreover, if $G$ is a $2$-walk $(a,b)$ linear graph, then the two main eigenvalues of $G$ are $\lambda_{m_1}, \lambda_{m_2}= \dfrac{a \pm \sqrt{a^2+4b}}{2}$.
\end{lemma}
\begin{theorem}\label{Adj_bound}
    Let $G$ be a graph with adjacency spectral radius $\rho(G)$. Then 

    $$\rho(G)^2 - \rho(G) \leq \kappa_2(G).$$
    If $G$ is connected, equality holds if and only if 
    \begin{enumerate}
        \item $G$ is a regular graph, or
        \item $G$ has exactly two main eigenvalues and their sum is $1$.
    \end{enumerate}
\end{theorem}
\begin{proof}
Let $x \in \mathbb{R}^n$ be an eigenvector associated with $\rho(G)$. For ease of notation we write $A(G)=A$. Since $A$ is a nonnegative matrix, we can choose $x$ to be a vector whose entries are nonnegative.
Note that,
    \begin{equation}\label{eq;A^2-A_rowsum}
        \left((A^2-A)\mathbf{1}\right)_v= \sum \limits_{u \in N_G(v)}d(u)-d(v) 
        = k_2(v). 
    \end{equation}
Define $p \in \mathbb{R}^n$ by $p_v=k_2(v)$. Using \eqref{eq;A^2-A_rowsum} we get, 
\begin{equation}\label{eq:kappa_term}
    x^{\top}(A^2-A)\mathbf{1} = x^{\top}p=\sum \limits_{t \in V(G)}x_t k_2(t) \leq \kappa_2(G) \sum \limits_{t \in V(G)}x_t.
\end{equation}
On the other hand,
\begin{equation}\label{eq:rho_term}
    x^{\top}(A^2-A)\mathbf{1}=\left((A^2-A)x\right)^{\top}\mathbf{1}=\left(\rho(G)^2-\rho(G)\right)x^{\top}\mathbf{1}=\left(\rho(G)^2-\rho(G)\right) \sum \limits_{t \in V(G)}x_t.
\end{equation}
 Combining \eqref{eq:kappa_term} and \eqref{eq:rho_term} we get,
\begin{equation}
    \left(\rho(G)^2-\rho(G)\right) \sum \limits_{t \in V(G)}x_t \leq \kappa(G) \sum \limits_{t \in V(G)}x_t.
\end{equation}
Since $x$ is nonzero and has nonnegative entries, we must have, $\rho(G)^2-\rho(G) \leq \kappa_2(G)$. 

Next suppose that $G$ is connected. Then the entries of $x$ can be chosen to be strictly positive. From \eqref{eq:kappa_term} it is clear that the equality holds in the bound if and only if $k_2(v)$ is the same for each vertex $v$. The regular graphs obviously satisfy this condition. Suppose $G$ is a non-regular graph satisfying this condition. Since $k_2(v)$ is the same for all vertices $v$ and equals $\kappa_2(G)$, by \eqref{eq;A^2-A_rowsum} we must have that 
$$A^2\mathbf{1}=A\mathbf{1}+\kappa_2(G) \mathbf{1}.$$
Since $G$ is not regular, $A\mathbf{1}, \mathbf{1}$ are linearly independent and hence the coefficients in the right-hand side of the above equation are unique. Therefore, $G$ is $2$-walk $\left(1, \kappa_2(G)\right)$ linear. Thus, by \Cref{lem:main_evalues}, $G$ has exactly two main eigenvalues and their sum is $1$.\\
Conversely, suppose that $G$ is a  graph with exactly two main eigenvalues and their sum equals 1. By \Cref{lem:main_evalues}, $G$ is a $2$-walk $(a,b)$ linear graph for some rational constants $a,b$. Since the two main eigenvalues add up to $1$, again using \Cref{lem:main_evalues}, $a=1$ and hence $k_2(v)$ must be constant for each $v$. Thus equality holds in the main spectral bound.
\end{proof}
    Now we obtain Nikiforov's bound as a corollary to \Cref{Adj_bound}.
\begin{corollary}[Nikiforov \cite{nikiforov2007bounds}]\label{niki_cor}
    Let $t \geq 2$ be an integer. If $G$ is a $K_{2,t}$-free graph on $n$ vertices then 
    \begin{equation}\label{eq:Adj_Global}
    \rho(G) \leq \frac{1+\sqrt{1+4(t-1)(n-1)}}{2}.
    \end{equation}
    If $G$ is connected, equality holds in \eqref{eq:Adj_Global} if and only if every pair of distinct vertices of $G$ has codegree equal to $t-1$.
\end{corollary}
\begin{proof}
    Let $v\in V(G)$. Since $G$ is $K_{2,t}$-free, $c(u,v)\leq t-1$ for all $u \in V(G)\setminus \{v\}$. Therefore, $k_2(v) \leq (n-1)(t-1)$. Since $v$ was chosen arbitrarily, $\kappa_2(G) \leq (n-1)(t-1)$. Thus from \Cref{Adj_bound} we get,
    \begin{align}
        &\rho(G)^2 - \rho(G) \leq \kappa_2(G) \leq (t-1)(n-1)   \label{eq:Mixed}\\
        \implies & \rho(G) \leq \frac{1+\sqrt{1+4(t-1)(n-1)}}{2}.  \notag
    \end{align}
    Suppose equality holds in \eqref{eq:Adj_Global} for a $K_{2,t}$-free connected graph $G$. Then equality must hold in both inequalities of \eqref{eq:Mixed}. By the proof of \Cref{Adj_bound}, equality in the first bound forces $k_2(v)$ to be constant for every vertex $v$. On the other hand, the second equality in \eqref{eq:Mixed} implies that there exists a vertex $w$ such that $k_2(w) =(t-1)(n-1)$. Combining them we get that $k_2(v)=(t-1)(n-1)$ for each vertex $v$ of $G$. Equivalently, each pair of distinct vertices have exactly $t-1$ common neighbors.

    Conversely, suppose every pair of distinct vertices has codegree equal to $t-1$. Then $k_2(v)$ is the same for each vertex $v$, which forces equality in the first inequality of \eqref{eq:Mixed}. Also, we get $\kappa_2(G) = (t-1)(n-1)$ and hence the second equality in \eqref{eq:Mixed} holds as well.
\end{proof}
\begin{remark}
The bound in~\Cref{Adj_bound} can be arbitrarily better than
Nikiforov's bound, even for $C_4$-free graphs.
Let $m\geq 8$ be a multiple of $4$ and let $G_m$ be the graph
obtained by subdividing each edge (that is replacing an edge $e=xy$ by edges $xz$ and $zy$ where $z$ is a new vertex) of $K_m$ exactly once and
adding a perfect matching among the subdivision vertices.
Such a matching exists since $\binom{m}{2}$ is even.
Observe that any two distinct vertices of $G_m$ have at most
one common neighbour. Thus, $G_m$ is $K_{2,2}$-free. Moreover,
\begin{equation*}
    n=\frac{m(m+1)}{2}
    \quad\text{and}\quad
    \Delta(G_m)=m-1.
\end{equation*}
Let $X$ and $Y$ denote the sets of original vertices and
subdivision vertices, respectively. Then
\begin{equation*}
    k_2(v)=\sum_{u\in N_{G_m}(v)}(d(u)-1)
    =
    \begin{cases}
        2(m-1), & \text{if } v\in X,\\
        2(m-2)+2, & \text{if } v\in Y.
    \end{cases}
\end{equation*}
Thus $k_2(v)$ is constant and equality holds in~\Cref{Adj_bound}.
Consequently,
\begin{equation*}
    \rho(G_m)^2-\rho(G_m)
    =\kappa_2(G_m)=2(m-1)
    < n-1=\frac{(m-1)(m+2)}{2}
    <\Delta(G_m)^2-\Delta(G_m).
\end{equation*}
In particular,
\begin{equation*}
    \frac{n-1}{\kappa_2(G_m)}
    =\frac{m+2}{4}\longrightarrow\infty
    \quad\text{as }m\longrightarrow\infty.
\end{equation*}
Thus, \Cref{Adj_bound} is sharp for this family and improves upon
Nikiforov's bound by an unbounded multiplicative factor.
\end{remark}
We now head towards generalising \Cref{Adj_bound}. For this, we first give an alternate characterisation of the term $k_s(v)$.
\begin{lemma}\label{lem:k_s_equi}
    For a vertex $v$ and an integer $s \geq 2$, we have
    $$k_s(v) = \sum \limits_{u \in N_G(v)} \binom{d(u)-1}{s-1}.$$
\end{lemma}
\begin{proof}
    $k_s(v)$ counts the number of common neighbors of all the vertices of a subset of cardinality $s$ of $V(G)$ that contains $v$. If a vertex $u$ is counted in this process, then there exists a subset $S$ with $v \in S$ and $|S|=s$; and all the vertices of $S$ are adjacent to $u$. This forms a unique pair $(S,u)$. Conversely, if a pair $(S,u)$ exists such that $v \in S, |S|=s$ and all the vertices in $S$ are adjacent to $u$ then $u$ must be counted in $k_s(v).$

    Thus $k_s(v)$ counts the pairs $(S,u)$ with $v \in S, |S|=s$ and $S \subseteq N_G(u)$. Once a neighbor of $v$ is fixed, the remaining $s-1$ vertices in the required subset can be chosen among the vertices in $N_G(u) \setminus \{v\}$. This must be done for all the neighbors of $v$ which gives the required summation formula.
\end{proof}

We shall need Jensen's inequality and its equality characterization to prove \Cref{adj_thm2}. 
\begin{lemma}\textup{\cite[Theorem~86, Section~3.8]{HardyLittlewoodPolya1952}}\label{lem:Jensen}
    Let $g$ be a continous convex function on an interval $I$. If $y_1, \dots, y_s \in I$ and $w_1, \dots, w_s \in \mathbb{R}_{\geq 0}$ with $ \sum \limits_{i=1}^{s}w_i=1$ then 
    $$g\left( \sum \limits_{i=1}^{s} w_i y_i \right) \leq \sum \limits_{i=1}^{s} w_i g(y_i).$$
    Equality holds if and only if either all the $y_i$'s for which $w_i > 0$ are constant or $f$ is linear on the interval containing all the $y_i$'s with $w_i >0$. Consequently, if $g$
is a continuous strictly convex function then equality holds if and only if $y_i$'s for which $w_i > 0$ are constant.
\end{lemma} 

\begin{theorem}\label{adj_thm2}
    Let $s \geq 2.$ If $\rho(G) \geq s-1$ then 
    $$\rho(G) \left( \rho(G)-1 \right) \dots \left( \rho(G)-(s-1) \right ) \leq (s-1)! \kappa_s(G).$$
    If $G$ is connected and $s \geq 3$ then equality holds if and only if $G$ is regular.
\end{theorem}
\begin{proof}
    Let $A=A(G)$, $\rho= \rho(G)$ and $x \in \mathbb{R}^n$ be a nonnegative vector such that $Ax = \rho x$ and $ \sum \limits_{v \in V(G)}x_v=1$.
    Adding each of the coordinates in the eigenvector equation gives
    \begin{equation}\label{eq:evect_sum}
        \sum \limits_{v \in V(G)} x_v d(v) = \rho \sum \limits_{v \in V(G)}x_v =\rho.
    \end{equation}
    Using the fact that for all $v$, $\kappa_s(G) \geq k_s(v)$ and using \Cref{lem:k_s_equi}, we obtain
    \begin{align*}
        (s-1)!\kappa_s(G) &\geq (s-1)!\sum \limits_{v \in V(G)}x_vk_s(v) \\
        &= \sum \limits_{v \in V(G)}x_v \left ( (s-1)! k_s(v) \right ) \\
        &= \sum \limits_{v \in V(G)}x_v \sum \limits_{u \in N_G(v)} \left( \prod \limits_{i=1}^{s-1} \left( d(u)-i \right ) \right ).
    \end{align*}
    Counting the occurrences of the product term of each vertex we get,
    \begin{align*}
        (s-1)! \kappa_s(G) & \geq \sum \limits_{v \in V(G)} \left( \prod \limits_{i=1}^{s-1} \left( d(v)-i \right ) \right ) \sum \limits_{u \in N_G(v)} x_u \\
        &=\rho \sum \limits_{v \in V(G)} x_v \left( \prod \limits_{i=1}^{s-1} \left( d(v)-i \right ) \right ) 
    \end{align*}
    where the equality comes from the eigen equation.
    Thus, it is enough to show that, 
    $$\sum \limits_{v \in V(G)} x_v \left( \prod \limits_{i=1}^{s-1} \left( d(v)-i \right ) \right ) \geq  \left( \prod \limits_{i=1}^{s-1} \left( \rho -i \right ) \right ).$$
    For this, we define a function $f$ as follows:
    $$
f(t) =
\begin{cases}
0, & \text{if } t \leq s-1,\\
\prod \limits_{i=1}^{s-1}(t-i), & \text{if } t \geq s-1.
\end{cases} 
$$
It can be easily checked that the function $f$ is convex on $\mathbb{R}$. Since $\rho \geq s-1$, using \Cref{lem:Jensen}, we obtain
\begin{align*}
    f\left ( \sum \limits_{v \in V(G)} x_v d(v) \right) &\leq \sum \limits_{v \in V(G)} x_v  f\left ( d(v) \right) \\
    \implies f(\rho) & \leq \sum \limits_{v \in V(G)} x_v f\left ( d(v) \right) \\ 
    \implies \left( \prod \limits_{i=1}^{s-1} \left( \rho -i \right ) \right ) & \leq \sum \limits_{v \in V(G)} x_v \left(\prod \limits_{i=1}^{s-1}\left (d(v)-i\right)\right) 
\end{align*}
where the second step follows from \eqref{eq:evect_sum}.

For the equality, from \Cref{lem:k_s_equi} it follows immediately that equality holds for every $s \geq 2$ if $G$ is regular. Conversely, let $G$ be a connected nonregular graph. Since $\rho \geq s-1$ and the maximum degree of a vertex is always atleast $\rho$, there is a vertex $u$ with $d(u) > s-1.$ If all the vertices have degree greater than $s-1$, the strict convexity of $f$ on $(s-1, \infty)$ and nonregularity of $G$ yields a strict inequality in Jensen's inequality step by \Cref{lem:Jensen} and hence the proven bound. Suppose there exists another vertex $w \in V(G)$ with $d(w) \leq s-1$ and equality holds in the Jensen's inequality step. Since $s \geq 3$, by \Cref{lem:Jensen} $f$ must be linear throughout the interval $[d(w), d(u)]$, a contradiction.
\end{proof}

As an application of \Cref{adj_thm2}, we obtain a bound for $K_{s,t}$-free graphs which asymptotically matches the bound from \cite{babai2009spectral}.
\begin{corollary}
    Let $2 \leq s \leq t$ be integers. If $G$ is a $K_{s,t}$-free graph on $n$ vertices then
    $$\rho(G) \leq (t-1)^{1/s}(n-1)^{1-1/s}+s-1.$$
\end{corollary}
\begin{proof}
    We may assume that $\rho(G) \geq s-1$. Since $G$ is $K_{s,t}$-free, $c(S) \leq t-1$ for every subset $S$ of $V(G)$ with $\vert S \vert =s$. Therefore, $k_s(v) \leq (t-1)\binom{n-1}{s-1}$ for every vertex $v$, and \Cref{adj_thm2} gives
    \begin{align*}
        \left(\rho(G)-(s-1)\right)^s &\leq \rho(G) \left( \rho(G)-1 \right) \dots \left( \rho(G)-(s-1) \right)\\
        &\leq (s-1)!\,(t-1)\binom{n-1}{s-1} \leq (t-1)(n-1)^{s-1}. \qedhere
    \end{align*}
\end{proof}

\subsection{Bound on Laplacian Spectral Radius}
In order to prove the main result in this subsection, we need the following bound, which is a Corollary of Theorem 1.4 in \cite{MR4516078}. A proof can be found in \cite{liu2026largest}.
\begin{lemma}\label{WCW}
    Let $G$ be a graph and let $w_v$ be a positive weight on each vertex $ v \in V(G)$. Then
    $$\sum \limits_{v \in V(G)} \dfrac{w_v}{w_v + \sum \limits_{u \in N_G(v)}w_u} \leq \alpha(G).$$
\end{lemma}
\begin{notation}For each vertex $v \in V(G)$, set $a(v)= \alpha(G[N_G(v)])$ and $$\sigma(G)= \max \limits_{uv \in E(G)}\sqrt{a(u)a(v)}.$$
For a graph $B$ and an integer $m \geq 1$, let $B[K_m]$ denote the graph obtained from $B$ by replacing each vertex with a copy of $K_m$ and joining every vertex of the copy for $x$ to every vertex of the copy for $y$ whenever $xy \in E(B)$. Such clique extensions were used in~\cite{liu2026largest}.\end{notation}
We prove the following bound for $\mu(G)$ by adapting the technique in \cite{liu2026largest}, and characterize equality.
\begin{theorem}\label{thm:Lap_Bound}
Let $G$ be a graph with Laplacian spectral radius $\mu(G)$ and maximum degree $\Delta(G)$. Then
    \begin{equation}\label{eq:mu_main_bound}
    \mu(G) \leq 2\bigg( 1 - \dfrac{1}{\sigma(G)+1}\bigg)(\Delta(G)+1).
    \end{equation}
Moreover, the following hold.\\
    (i) If $\sigma(G)=1$, then $G$ is a disjoint union of cliques and equality holds.\\
    (ii) If $\sigma(G) >1$, then  equality holds if and only if $\sigma(G) \in \mathbb{Z}$ and $G$ has a connected component isomorphic to $B[K_m]$, where $B$  is a connected $\sigma(G)$-regular bipartite graph and $$m=\frac{\Delta(G)+1}{\sigma(G)+1} \in \mathbb{Z}.$$
\end{theorem}
\begin{proof}
    We will first prove the inequality. Let $0 \neq x \in \mathbb{R}^n$ and $$S:=\supp(x)=\{u \in V(G): x_u \neq 0\}.$$ Define $y \in \mathbb{R}^{\vert S \vert}$ by $y_s= \vert x_s \vert$ for each $s \in S$. For ease in notation we will be using $\sigma$ for $\sigma(G)$ and $\Delta$ for $\Delta(G)$.

    We now construct two spanning subgraphs of $G[S]$. Let $F$ be the graph with $V(F)=S$ and $E(F)= \{uv \in E(G) : x_ux_v < 0\}$ and $H$ be the graph with $V(H)=S$ and $E(H)= \{uv \in E(G) : x_ux_v > 0\}$.

    Let $v \in S$. Then all the coordinates of $x$ corresponding to the neighbors of $v$ in $F$ have the same sign. Hence, by definition of $H$, $H[N_F(v)]=G[N_F(v)]$. Also $N_F(v) \subseteq N_G(v)$. Therefore, $H[N_F(v)]$ is an induced subgraph of $G[N_G(v)]$. Hence 
    \begin{equation}\label{eq:H_ind}
     \alpha(H[N_F(v)]) \leq \alpha(G[N_G(v)])=a(v).   
    \end{equation}
Now we define another vector $z \in \mathbb{R}^{\vert S \vert}$ by $z_s=1+\dfrac{\left(A(H)y\right)_s}{y_s}$ for each $s \in S$. Using \Cref{WCW} on the graph $H[N_F(v)]$ and the vector $y$, we get
\begin{align}\label{eq:CW_H}
    \sum \limits_{u \in N_F(v)}\dfrac{1}{z_u}&=
    \sum \limits_{u \in N_F(v)} \dfrac{y_u}{y_u + \sum \limits_{t \in N_H(u)}y_t}  \notag\\
    &\leq \sum \limits_{u \in N_F(v)} \dfrac{y_u}{y_u + \sum \limits_{t \in N_H(u) \cap N_F(v)}y_t}  \notag\\
    &\leq \alpha(H[N_F(v)]) \leq a(v)
\end{align}
where the last inequality is obtained from \eqref{eq:H_ind}.
Define a diagonal matrix $Z$ by $Z=\diag(z_s)$. Since $z_s > 1$ for each $s \in S$, $Z$ is invertible, and we define $B:=A(F)Z^{-1}$. 
\begin{equation}\label{eq:B1}
    (B\mathbf{1})_v=\sum \limits_{u \in N_F(v)}\dfrac{1}{z_u}\leq a(v).
\end{equation}
Thus if $a(v) \geq 1$, we get
\begin{align}
    (B^2\mathbf{1})_v&= \sum \limits_{u \in N_F(v)}\dfrac{(B\mathbf{1})_u}{z_u}  \notag \\
    &\leq \sum \limits_{u \in N_F(v)} \dfrac{a(u)}{z_u}  \notag \\
    &\leq \dfrac{\sigma^2}{a(v)}\sum \limits_{u \in N_F(v)} \dfrac{1}{z_u}  \notag \\
    &\leq \sigma^2  \label{eq:B2_Sigma_2}
\end{align}
where the second inequality is obtained by multiplying and dividing by $a(v)$ and using $a(u)a(v) \leq \sigma^2$ for $uv \in E(G)$, and the last inequality follows from \eqref{eq:B1}. If $a(v)=0$, then $N_F(v)$ is empty and consequently $0 = (B^2\mathbf{1})_v \leq \sigma^2$.

The spectral radius $\rho(B^2)$ satisfies the following
\begin{equation}\label{eq:rho_B_2}
   \rho(B)^2= \rho(B^2)\leq \|B^2\|_{\infty}=\max \limits_{v \in S}(B^2 \mathbf{1})_v \leq \sigma^2
\end{equation}
where the last inequality is obtained from \eqref{eq:B2_Sigma_2}.
Thus we have 
\begin{equation}\label{eq:rho_B}
    \rho(B) \leq \sigma.
\end{equation}
Define $M=Z^{-1/2}A(F)Z^{-1/2}$. One can check that $M$ is similar to $B$ and hence the spectral radius $\rho(M)$ satisfies $\rho(M) = \rho(B) \leq \sigma$.
For a vector $q \in \mathbb{R}^{\vert S \vert}$ defined by $q=Z^{1/2}y$, by Rayleigh's Theorem,
\begin{equation}\label{eq:Rayleigh_q}
    q^{\top}Mq \leq \rho(M) q^{\top}q.
\end{equation}
But,
\begin{equation}\label{eq:Rayleigh_LHS}
    q^{\top}Mq=y^{\top}Z^{1/2}Z^{-1/2}A(F)Z^{-1/2}Z^{1/2}y=y^{\top}A(F)y,
\end{equation}
and 
\begin{equation}\label{eq:Rayeligh_RHS}
    q^{\top}q=y^{\top}Z^{1/2}Z^{1/2}y=y^{\top}Zy.
\end{equation}
Combining \eqref{eq:Rayleigh_q}, \eqref{eq:Rayleigh_LHS} and \eqref{eq:Rayeligh_RHS}, we get
\begin{equation}\label{eq:Rayleigh_A(F)}
    y^{\top}A(F)y \leq \rho(M) (y^{\top}Zy) \leq \sigma y^{\top}Zy.
\end{equation}
On the other hand,
\begin{align}
    y^{\top}Zy &= \sum \limits_{u \in S} z_uy_u^2  \notag \\
    &= \sum \limits_{u \in S}\bigg(1+\dfrac{(A(H)y)_u}{y_u}\bigg)y_u^2   \notag \\
    &= \sum \limits_{u \in S} \big(y_u^2 + (A(H)y)_uy_u \big)   \notag \\
    &=y^{\top}y + y^{\top}A(H)y  \label{eq:Rayleigh_Z}.
\end{align}
By \eqref{eq:Rayleigh_A(F)} and \eqref{eq:Rayleigh_Z},
\begin{equation}\label{eq:Mixed_Rayleigh}
    y^{\top}A(F)y \le \sigma y^{\top}y + \sigma y^{\top}A(H)y .
\end{equation}
Set $Y_1= \dfrac{y^{\top}A(F)y}{y^{\top}y}$ and $Y_2= \dfrac{y^{\top}A(H)y}{y^{\top}y}$.
Dividing \eqref{eq:Mixed_Rayleigh} by $y^{\top}y$ gives
\begin{equation}\label{Y_1-sigmaY_2}
    Y_1-\sigma Y_2 \leq \sigma.
\end{equation}
On the other hand,
\begin{align}
    y^{\top}A(F)y + y^{\top}A(H)y &= 2 \sum \limits_{uv \in E(G[S])}y_uy_v  \notag \\
    &\leq  \sum \limits_{uv \in E(G[S])}(y_u^2+y_v^2)  \notag \\
    &= \sum \limits_{v \in S}d_{G[S]}(v)y_v^2 \leq \Delta \sum \limits_{v \in S}y_v^2 \notag \\
    &= \Delta y^{\top}y .  \label{eq:Double_Rayleigh}
\end{align}
Thus,
\begin{equation}\label{eq:Y_1+Y_2}
    Y_1+Y_2 \leq \Delta.
\end{equation}
Also by definition of $F$ and $H$ we can observe that,
\begin{equation*}
  x^{\top}A(G)x=y^{\top}A(H)y-y^{\top}A(F)y.
\end{equation*}
Dividing throughout by $x^{\top}x$ and observing that $x^{\top}x=y^{\top}y$, we get
\begin{equation}\label{eq:Y_2-Y_1}
    Y_2-Y_1=\dfrac{x^{\top}A(G)x}{x^{\top}x}.
\end{equation}
Note that,
\begin{equation}\label{C1-C2-eq}
    Y_1-Y_2=C_1(Y_1-\sigma Y_2)+C_2(Y_1+Y_2)
\end{equation}
where $C_1= \dfrac{2}{\sigma+1}, \quad C_2= \dfrac{\sigma-1}{\sigma+1}$. Since $G$ has an edge, $\sigma \geq 1$, therefore $C_1,C_2 \geq 0$.
Thus using \eqref{Y_1-sigmaY_2}, \eqref{eq:Y_1+Y_2}, \eqref{eq:Y_2-Y_1} and \eqref{C1-C2-eq}, we obtain
\begin{align}\label{Raleigh-quotient-bound}
    x^{\top}L(G)x&=x^{\top}D(G)x-x^{\top}A(G)x \notag \\
    \dfrac{x^{\top}L(G)x}{x^{\top}x}&= \dfrac{\sum \limits_{v \in S}d(v)y_v^2}{y^{\top}y}+(Y_1-Y_2)\notag \\
    &\leq \Delta +\dfrac{2\sigma}{\sigma+1}+\dfrac{\sigma-1}{\sigma+1}\Delta \notag  \\
    &= \dfrac{\sigma \Delta+\Delta+2\sigma+\Delta \sigma -\Delta}{\sigma+1} \notag  \\
    &=\dfrac{2\sigma(\Delta+1)}{\sigma+1}.
\end{align}
Therefore, by the Rayleigh quotient formula,

$$\mu(G) = \max \limits_{0 \neq x \in \mathbb{R}^n} \dfrac{x^{\top}L(G)x}{x^{\top}x} \leq \dfrac{2\sigma(\Delta+1)}{\sigma+1}.$$

Now we will characterize the extremal graphs for which equality holds in the above inequality. We will divide the analysis into two cases.
\\\textbf{Case $1$: } $\sigma(G)=1$.\\
    Let $uv \in E(G)$. Then $a(u) \geq 1$ and $a(v) \geq 1$. Also, $a(u)a(v) \leq \sigma^2=1$. Thus $a(u)=a(v)=1$. Therefore, for any nonisolated vertex $w$ in $G$, $G[N(w)]$ is a clique.\\
    Suppose $C$ is a nontrivial component of $G$ which is not a clique. Let $p,q \in V(C)$ with $p \not\sim q$. Let a shortest path from $p$ to $q$ be given by
    $$
p=x_0 \sim x_1\sim \dots \sim x_t=q
    $$
    where $t>1$.
    Since $a(x_1)=1$ and $x_0,x_2 \in N(x_1)$, we have $x_0\sim x_2$. Thus $x_0 \sim x_2\sim \dots \sim x_t$ is a shorter $pq$ path, a contradiction. So, $C$ is a clique. Therefore, $G$ is a disjoint union of cliques.
    In this case, we have $\mu(G)=\Delta+1$, so equality holds.\\
    \textbf{Case 2: } $\sigma(G) > 1$.\\
    We settle this case in a series of claims.
    \begin{claim}\label{cl:connected}
    Equality in \eqref{eq:mu_main_bound} holds for a graph $G$ if and only if $G$ has a connected component $C$ such that $\sigma(C)=\sigma(G)$, $\Delta(C)=\Delta(G)$, and $C$ attains equality in \eqref{eq:mu_main_bound}.
    \end{claim}
    \begin{proof}
    Suppose that $G$ attains equality. Choose a connected component $C$ such that $\mu(C)=\mu(G)$. We have $\sigma(C) \leq \sigma(G)$ and $\Delta(C) \leq \Delta(G)$. Thus by the bound proven for $\mu(G)$ we obtain
    $$
\mu(G)=\mu(C)\leq \frac{2\sigma(C)}{\sigma(C)+1}(\Delta(C)+1)\leq \frac{2\sigma(G)}{\sigma(G)+1}(\Delta(G)+1).
    $$
    Hence equality for $G$ implies $\sigma(C)=\sigma(G)$, $\Delta(C)=\Delta(G)$ and  equality in \eqref{eq:mu_main_bound} for $C$.\\
    Conversely, if a component $C$ satisfies these two parameter equalities and attains equality in \eqref{eq:mu_main_bound}, then
    $$
\mu(G) \geq \mu(C)=\frac{2\sigma(C)}{\sigma(C)+1}(\Delta(C)+1)=\frac{2\sigma(G)}{\sigma(G)+1}(\Delta(G)+1).
    $$
    Alongwith the proven lower bound, we get equality for $G$.
    \end{proof}
    Therefore, it remains to characterize equality for connected graphs.\\
    Now suppose that  $G$ is a connected graph and $\mu(G)=\frac{2\sigma(\Delta+1)}{\sigma+1}$. For ease of notation, we write $\mu$ for $\mu(G)$. Let $x$ be an eigenvector corresponding to $\mu$. 
    \begin{claim}\label{cl:F_H_reg}
        $F$ is $\frac{\mu}{2}$-regular and $H$ is $\left( \Delta- \frac{\mu}{2}\right)$-regular.
    \end{claim}
    \begin{proof}
    Since $\sigma >1$, both coefficients in \eqref{C1-C2-eq} are positive. Hence equality in \eqref{Raleigh-quotient-bound}  forces equality in  \eqref{Y_1-sigmaY_2} and \eqref{eq:Double_Rayleigh}.
     From equality in \eqref{eq:Double_Rayleigh}, we have
     
\begin{enumerate}[label=\arabic*., ref=\arabic*.]
    \item\label{1}
    $2\sum\limits_{uv\in E(G[S])}y_uy_v
    =\sum\limits_{uv\in E(G[S])}(y_u^2+y_v^2)$.

    \item\label{2}
    $\sum\limits_{v\in S}d_{G[S]}(v)y_v^2
    =\Delta\sum\limits_{v\in S}y_v^2$.
\end{enumerate}
     Condition~\ref{2} implies that $d_{G[S]}(v)=\Delta$ for every $v \in S$, and therefore, we get that no vertex of $S$ has a neighbor outside $S$. Since we assume $G$ to be connected, $S=V(G)$. From condition~\ref{1} $y$ is constant on every edge and since $G$ is connected, $y$ is constant throughout $G$.
     Let $x_v \in \{ -c,+c \}$ for $v \in V(G)$ for some $c >0$. 
     Since $L(G)=D(G)-A(G)$, we have 
     $$
(L(G)x)_v=d_G(v)x_v-\sum\limits_{u \in N_G(v)}x_u=\sum\limits_{u \in N_G(v)}(x_v-x_u).
     $$
     If $uv \in E(H)$, then $x_ux_v>0$ and hence $x_u=x_v$.
     If $uv \in E(F) $, then $x_ux_v<0$ and hence $x_v-x_u=2x_v$. Thus $(L(G)x)_v=2d_F(v)x_v$. Since $(L(G)x)_v=\mu x_v$, we have $d_F(v)=\frac{\mu}{2}$ for every $v \in V(G)$. Thus $F$ is $\frac{\mu}{2}$-regular.\\
     Also $d_H(v)+d_F(v)=d_G(v)=\Delta$. Thus $d_H(v)=\Delta-\frac{\mu}{2}$. Therefore $H$ is $(\Delta-\frac{\mu}{2})$-regular.
     \end{proof}
     We now show that the parameter $a(v)$ is same for all the vertices.
     \begin{claim}\label{cl:a_v_equals_sigma}
         For every vertex $v \in V(G)$, $a(v)=\sigma$.
     \end{claim}
     \begin{proof}
     Recall that $y=c\mathbf{1}$. We have 
     \begin{align}
         z_v=1+\frac{(A(H)y)_v}{y_v}&=1+d_H(v)    \label{eq:z_v_d_H}\\
         &=\Delta-\frac{\mu}{2}+1.   \label{z_v-Delta-mu}
     \end{align}
     Also
     $$
Y_1=\frac{y^{\top} A(F)y}{y^\top y}=\frac{c^2\mathbf{1}^\top A(F)\mathbf{1}}{c^2 \mathbf{1}^\top \mathbf{1}}=\frac{\mu}{2}.
     $$
   Similarly
   $$
Y_2=\frac{y^{\top} A(H)y}{y^\top y}=\Delta - \frac{\mu}{2}.
   $$
   From equality in \eqref{Y_1-sigmaY_2}, we have 
   \begin{align}\label{mu/2}
       &Y_1-\sigma Y_2=\sigma \notag\\
       \implies &\frac{\mu}{2}-\sigma\Delta+\frac{\sigma \mu}{2}=\sigma \notag \\
       \implies&\frac{\mu}{2}=\frac{\sigma(\Delta+1)}{\sigma+1}.
   \end{align}
   Using \eqref{z_v-Delta-mu} and \eqref{mu/2}, we obtain
   \begin{align}\label{z_v-Delta-Sigma}
       z_v=\Delta-\frac{\mu}{2}+1=\Delta-\frac{\sigma(1+\Delta)}{1+\sigma}+1=\frac{\Delta+1}{\sigma+1}.
   \end{align}
   From \eqref{eq:CW_H}, we have
   $$
\sum\limits_{u \in N_F(v)}\frac{1}{z_u} \leq a(v)
   $$
   for every $v \in V(G)$. Using ~\Cref{cl:F_H_reg}, \eqref{mu/2} and \eqref{z_v-Delta-Sigma}, we obtain
   \begin{align*}
       \sum\limits_{u \in N_F(v)}\frac{1}{z_u} =\frac{\mu}{2}\left(\frac{\sigma+1}{\Delta+1}\right) &\leq a(v) \implies
       \sigma\leq a(v)
   \end{align*}
  for every $v \in V(G)$. But for $uv \in E(G)$, by definition $a(u)a(v) \leq \sigma^2$. Thus $a(v)=\sigma$ for every $v \in V(G)$. 
  \end{proof}
  Using ~\Cref{cl:a_v_equals_sigma}, $\sigma \in \mathbb{Z}$. Moreover using \eqref{eq:z_v_d_H} and \eqref{z_v-Delta-Sigma}, we obtain 
  $$
\frac{\Delta+1}{\sigma+1}=1+d_H(v) \in \mathbb{Z}.
  $$
 Fix $v \in V(G)$. Let $J_v=H[N_F(v)]$. 
 \begin{claim}\label{cl:J_v_struc}
     $$J_v \cong \sigma K_{\frac{\Delta+1}{\sigma+1}}.$$
 \end{claim}
 \begin{proof}
 Since $d_F(v)=\frac{\mu}{2}$, we have $\vert V(J_v)\vert=\frac{\mu}{2}$. Also $d_H(v)=\Delta-\frac{\mu}{2}$. Thus $\Delta(J_v)\leq \Delta -\frac{\mu}{2}$. Then every vertex of $J_v$ is in $I$ or has a neighbor in $I$ (maximum independent set is also dominating). Thus $$V(J_v)=\bigcup\limits_{s \in I} N_{J_v}[s] .$$ From~\eqref{eq:H_ind} we have $\vert I\vert=\alpha(J_v) \leq a(v)=\sigma $. Therefore
\begin{align}\label{mu/2-using-I}
    \frac{\mu}{2}=\vert V(J_v)\vert &=\left \vert \bigcup\limits_{s \in I} N_{J_v}[s] \right \vert \notag \\
    &\leq \sum\limits_{s \in I}\vert N_{J_v}[s] \vert \notag \\
    &\leq\vert I \vert \left(\Delta-\frac{\mu}{2}+1\right)\notag \\
    &\leq \sigma \left(\Delta-\frac{\mu}{2}+1\right).
\end{align}
From \eqref{mu/2} and \eqref{z_v-Delta-Sigma} we have
$$
\frac{\mu}{2}=\frac{\sigma(\Delta+1)
}{\sigma+1}=\sigma\left (\Delta-\frac{\mu}{2}+1 \right).
$$
Thus equality holds in \eqref{mu/2-using-I}. Therefore
\begin{enumerate}[label=(\roman*), ref=(\roman*)]
    \item\label{3}
    $|I|=\sigma$.

    \item\label{4}
    $|N_{J_v}[s]|=\Delta-\frac{\mu}{2}+1$
    for each $s\in I$.

    \item\label{5}
    $N_{J_v}[s_1]\cap N_{J_v}[s_2]=\varnothing$
    for $s_1,s_2\in I$ and $s_1\neq s_2$.
\end{enumerate}
Let $t \in I$ and  $a,b \in N_{J_v}[t]$  such that $a \not\sim b$. From condition~\ref{5} $a$ and  $b$ are not adjacent to any vertex in $I \setminus \{t\}$. Thus $(I \setminus \{t\}) \cup \{a,b\}$ is an independent set with cardinality $\vert I \vert +1$, contradicting the maximality of $I$. Thus $N_{J_v}[t]$ is a clique for every $t \in I$.\\
By condition~\ref{4}, each vertex in $N_{J_v}[t]$ has $\Delta-\frac{\mu}{2}$ neighbors, which is also the maximum possible degree for a vertex in $J_v$. Thus $J_v$ consists of disjoint cliques of order $\Delta-\frac{\mu}{2}+1$. Using condition~\ref{3}, we have for each $v \in V(G)$
\begin{align*}
    J_v=H[N_F(v)]\cong \sigma K_{\Delta-\frac{\mu}{2}+1}=\sigma K_{\frac{\Delta+1}{\sigma+1}}.
\end{align*}
\end{proof}

\begin{claim}\label{cl:H_struc}
    $H$ is a disjoint union of cliques of order $\frac{\Delta+1}{\sigma+1}$.
\end{claim}
\begin{proof}
Fix $v \in V(G)$. Using \Cref{cl:F_H_reg} and the fact that $\mu>0$, we have $v \in N_F(u)$ for some $u$, and then $v$ belongs to some clique in $H[N_F(u)]$. Since $v$ already has $\Delta-\frac{\mu}{2}$ neighbors in this clique, which by \Cref{cl:F_H_reg} is maximum possible in $H$, we have that $H$ is a disjoint union of cliques of order $\frac{\Delta+1}{\sigma+1}$.
\end{proof}
We now complete the proof of Case 2. Let $Q$ and $R$ be cliques in $H$ which have an edge between them in $G$. Let the edge be $uv$ with $u \in V(Q)$ and $v \in V(R)$. Then $uv \in E(F)$ i.e.,$v \in N_F(u)$. Since
$$
G[N_F(u)]=H[N_F(u)]\cong \sigma K_{\frac{\Delta+1}{\sigma+1}},
$$
and the clique of $H[N_F(u)]$ containing $v$ lies in $N_H[v] = V(R)$ and has order $\frac{\Delta+1}{\sigma+1} = |V(R)|$, we have $V(R) \subseteq N_F(u)$ in $G$. Let $w \in V(R)$. Then $u \in N_F(w)$ and hence $V(Q) \subseteq N_F(w)$ in $G$. Thus every vertex of $Q$ is adjacent to every vertex of $R$ in $G$. This implies that two components of $H$ are either completely adjacent or disjoint in $G$.\\
Therefore, if cliques of $H$ are contracted into vertices, we get a bipartition determined by the sign of the corresponding $x$ coordinates. We denote this bipartite graph by $B$. Since the cliques of $H$ have order $\frac{\Delta+1}{\sigma+1}$,
$$
G \cong B\left[K_{\frac{\Delta+1}{\sigma+1}}\right].
$$
Since $G$ is connected, $B$ is also connected. Each vertex in $G$ has $\frac{\mu}{2}$ neighbors in $F$. From \eqref{mu/2}, we have 
$$
\frac{\frac{\mu}{2}}{\frac{\Delta+1}{\sigma+1}}=\sigma.
$$
Thus $B$ is $\sigma$-regular.\\
Conversely, suppose that $\sigma \in \mathbb{Z}$ and $G \cong B[K_m]$, where $B$ is a connected $\sigma$-regular bipartite graph and $m=\frac{\Delta+1}{\sigma+1} \in \mathbb{Z}$. 
Consider the vector $x$ by assigning $1$ to all the vertices of one partition and $-1$ to all the vertices of the other partition of $B$. Then
$$
(L(G)x)_v=\sum\limits_{u \in N_G(v)}(x_v-x_u)=2\sigma mx_v.
$$
Thus $L(G)x=2\sigma mx$. Consequently, $\mu(G) \geq 2\sigma m$. Also 
$$
\frac{2\sigma}{\sigma+1}(\Delta+1)=\frac{2\sigma}{\sigma+1}(\sigma+1)m=2\sigma m.
$$ By the inequality proved for $\mu(G)$, we have $\mu(G)\leq 2\sigma m$. Therefore 
$$
\mu(G)=2\sigma m=\frac{2\sigma}{\sigma+1}(\Delta+1).
$$
~\Cref{cl:connected} completes the proof for an arbitrary graph $G$. 
\end{proof}

\begin{corollary}[Liu-Ning \cite{liu2026largest}]\label{cor:Liu-Ning}
    Let $k \geq 2$ be an integer. If $G$ is induced-$K_{1,t}$-free then 
    \begin{equation}\label{eq:LN}
        \mu(G) \leq 2\bigg (1-\dfrac{1}{t}\bigg)(\Delta(G)+1).
    \end{equation}
\end{corollary}

\begin{proof}
    Fix $v \in V(G)$. Since $G$ is induced $K_{1,t}$-free, $a(v) \leq t-1$. Thus $\sigma(G) \leq t-1$. Since the function $1-\dfrac{1}{x}$ is increasing for $x \geq 1$, we get the required result as a consequence of \Cref{thm:Lap_Bound}.
\end{proof}
\Cref{cor:Liu-Ning} recovers the bound of Liu and Ning~\cite{liu2026largest}, who proved \eqref{eq:LN} for graphs with $\alpha(G[N_G(v)])\leq t-1$ for every $v\in V(G)$, that is, for induced-$K_{1,t}$-free graphs. They also showed that \eqref{eq:LN} is sharp: using the clique extensions as used by Aharoni, Alon and Berger~\cite{https://doi.org/10.1002/jgt.22004}, they observed that $B[K_m]$ attains equality in \eqref{eq:LN} for every $(t-1)$-regular bipartite graph $B$ and every $m\geq1$. Since \Cref{thm:Lap_Bound} replaces $t-1$ by the local parameter $\sigma(G)$ and also characterizes equality, we can now determine all extremal graphs for \eqref{eq:LN}. In particular, for $t\geq3$, these clique extensions are essentially the only ones.
\begin{corollary}\label{cor:LN-equality}
    Let $t \geq 3$ be an integer and let $G$ be an induced-$K_{1,t}$-free graph. Then equality holds in \eqref{eq:LN} if and only if $G$ has a connected component isomorphic to $B[K_m]$, where $B$ is a connected $(t-1)$-regular bipartite graph and $m=\frac{\Delta(G)+1}{t} \in \mathbb{Z}$. For $t=2$, equality holds in \eqref{eq:LN} for every induced-$K_{1,2}$-free graph.
\end{corollary}
\begin{proof}
    Since $\sigma(G) \leq t-1$ and the function $1-\dfrac{1}{x}$ is strictly increasing for $x \geq 1$, equality holds in \eqref{eq:LN} if and only if $\sigma(G)=t-1$ and equality holds in \Cref{thm:Lap_Bound}. If $t=2$, then $\sigma(G)=1$, and the claim follows from \Cref{thm:Lap_Bound}(i). Let $t \geq 3$. If equality holds in \eqref{eq:LN}, then $\sigma(G)=t-1>1$ and \Cref{thm:Lap_Bound}(ii) gives the required component. 
    For the converse part, let $v \in V(G)$.  The neighbors of $v$ outside its own clique induce $t-1$ copies of $ K_m$. The remaining $m-1$ neighbors form a clique and are adjacent to every other vertex of $N_G(v)$. Hence $a(v)=t-1$. So $\sigma(G)=t-1$, and \Cref{thm:Lap_Bound}(ii) gives equality.
\end{proof}

\begin{remark}
Now we present a family of examples which proves that the difference between the right-hand side of the bounds in \Cref{thm:Lap_Bound} and \Cref{cor:Liu-Ning} can be arbitrarily large.

    Let $k \geq 4$. Let $G_k$ be a graph obtained from $K_3$ and $K_{1,k-2}$ by joining the dominating vertex of $K_{1,k-2}$ and a vertex of $K_3$ with an edge. $G_k$ is an induced-$K_{1,k}$-free graph. 
 
\begin{figure}[ht]
\centering
\begin{tikzpicture}[
    vertex/.style={circle,fill=black,inner sep=1.8pt},
    every edge/.style={draw,thick}
]

\node[vertex] (a) at (0,0) {};
\node[vertex] (b) at (3,0) {};

\draw (a) -- (b);

\node[vertex] (x1) at (-1.6,0.9) {};
\node[vertex] (x2) at (-1.6,-0.9) {};
\draw (a) -- (x1);
\draw (a) -- (x2);
\draw (x1) -- (x2);

\node[vertex] (y1) at (5,1.6) {};
\node[vertex] (y2) at (5,0.6) {};
\node[vertex] (y3) at (5,-0.6) {};
\node[vertex] (y4) at (5,-1.6) {};

\draw (b) -- (y1);
\draw (b) -- (y2);
\draw (b) -- (y3);
\draw (b) -- (y4);

\node[right=3pt] at (5.0,1.6) {$1$};
\node[right=3pt] at (5,0.6) {$2$};
\node[right=3pt] at (4.5,0.1) {$\vdots$};
\node[right=3pt] at (5,-0.6) {$k-3$};
\node[right=3pt] at (5,-1.6) {$k-2$};

\end{tikzpicture}
\caption{The graph $G_k$ obtained from $K_3$ and $K_{1,k-2}$ by joining the dominating vertex of $K_{1,k-2}$ and a vertex of $K_3$ by an edge.}
\label{fig:Gk}
\end{figure}
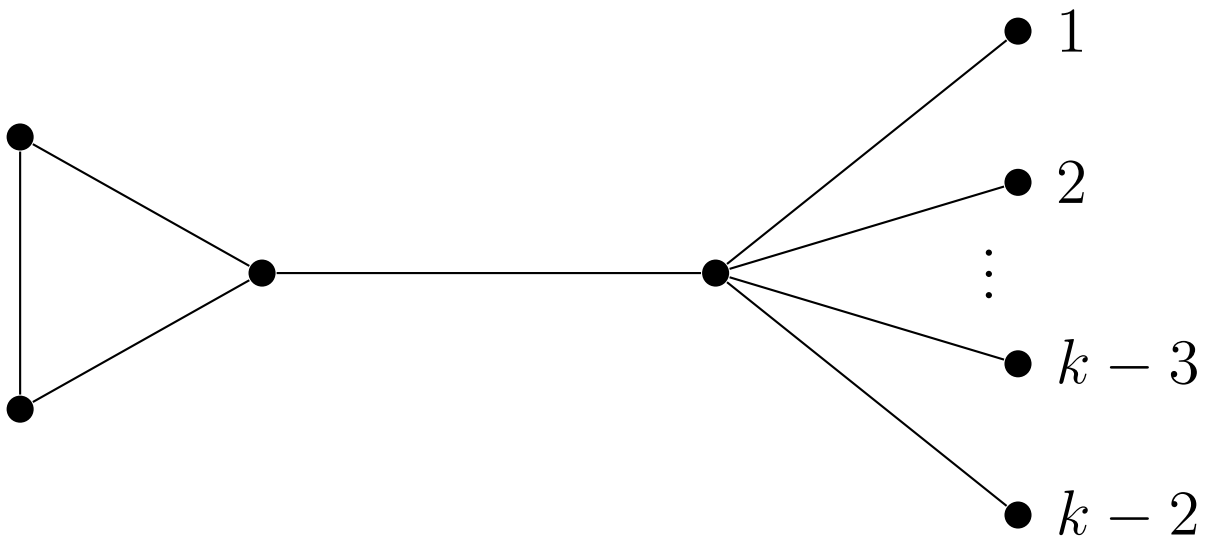
    
    $\sigma(G)$ is attained for the edge joining the dominating vertex and the vertex of $K_3$ and $\sigma(G)= \sqrt{2(k-1)}$. \Cref{cor:Liu-Ning} gives 
    $$\mu(G) \leq 2k \bigg(\dfrac{k-1}{k}\bigg).$$
    On the other hand, \Cref{thm:Lap_Bound} gives 
    $$\mu(G) \leq 2k \Bigg(\dfrac{\sqrt{2(k-1)}}{\sqrt{2(k-1)}+1}\Bigg).$$
    Note that the difference is
    $$ 2k \bigg(\dfrac{k-1}{k}\bigg)-2k \Bigg(\dfrac{\sqrt{2(k-1)}}{\sqrt{2(k-1)}+1}\Bigg)= \dfrac{2k}{\sqrt{2(k-1)}+1}-2
    $$
    which can be arbitrarily large when $k$ (and thus $n$, the number of vertices) is large.
\end{remark}
\section*{AI usage declaration}
The authors acknowledge the use of Claude (Opus 5.5, Anthropic; accessed December 2026) to check for typographical erros. The authors also acknowledge the use of ChatGPT (GPT-6.3 Astra, OpenAI; accessed December 2026) only to extend equality case argument in \Cref{thm:Lap_Bound} to disconnected graphs (\Cref{cl:connected}) and obtain the subdivision graph example that improves upon the Nikiforov bound. All mathematical statements have been independently verified by the authors, who are solely responsible for the correctness of the results presented in this paper.
\section*{Acknowledgments}
Abhay Jayarajan acknowledges support from the DST INSPIRE Fellowship (IF220692). M.~Rajesh Kannan acknowledges financial support from ANRF-CRG, India (File No.\ CRG/2023/002747). Rahul Roy thanks the University Grants Commission (UGC), India, for financial support (NTA Ref. No. 231610209574). Rajat Adak is supported by TCS Research Scholar Program.
\bibliographystyle{plain}
\bibliography{references}

\vspace{10mm}

    \affl{Rajat Adak}{rajatadak@iisc.ac.in, rajatadak21@gmail.com}{ Department of Computer Science and Automation, Indian Institute of Science, Bengaluru, India.}

	\affl{Abhay Jayarajan}{ma23resch02001@iith.ac.in, abhayjayarajan@gmail.com}{ Department of Mathematics, Indian Institute of Technology Hyderabad, Kandi, Sangareddy 502284, India.}
	
	\affl{M. Rajesh Kannan}{rajeshkannan@math.iith.ac.in, rajeshkannan1.m@gmail.com}{Department of Mathematics, Indian Institute of Technology Hyderabad, Kandi, Sangareddy 502284, India.}

    \affl{Rahul Roy}{ma23resch11004@iith.ac.in, rahulroy13832@gmail.com}{ Department of Mathematics, Indian Institute of Technology Hyderabad, Kandi, Sangareddy 502284, India.}
 \end{document}